\documentclass[11pt,a4paper,leqno]{amsart}

\usepackage[utf8]{inputenc}
\usepackage[T1]{fontenc}
\usepackage{amsfonts}
\usepackage{amsmath}
\usepackage{amssymb}
\usepackage{enumitem}
\usepackage{palatino}
\usepackage{xcolor}
\usepackage{microtype}
\usepackage{tikz}
\usepackage[
    colorlinks=true,
    linkcolor=blue,
    citecolor=blue,
    urlcolor=blue
]{hyperref}

\newcommand{\R}{\mathbb{R}}
\numberwithin{equation}{section}

\swapnumbers
\theoremstyle{plain}
\newtheorem{thm}[equation]{Theorem}
\newtheorem{lem}[equation]{Lemma}
\newtheorem{prop}[equation]{Proposition}
\newtheorem{exmp}[equation]{Example}
\theoremstyle{remark}
\newtheorem{rem}[equation]{Remark}

\newcommand{\mc}{\mathcal C_{b,c}}
\newcommand{\sph}{\mathbb S^{d-1}}

\hypersetup{
    pdftitle={On Mixed Commutators of Singular Integrals},
    pdfauthor={Jinsong Li and Yuhao Wu}
}
\title[On Mixed Commutators of Singular Integrals]{On Mixed Commutators of Singular Integrals}
\author{Jinsong Li}
\address{Center for Applied Mathematics, Tianjin University, Weijin Road 92, 300072 Tianjin, China}
\email{ljs@tju.edu.cn}
\author{Yuhao Wu}
\address{Center for Applied Mathematics, Tianjin University, Weijin Road 92, 300072 Tianjin, China}
\email{yuhao\_wu@tju.edu.cn}

\makeatletter
\@namedef{subjclassname@2020}{\textup{2020} Mathematics Subject Classification}
\makeatother

\begin{document}
\allowdisplaybreaks[2]
\begin{abstract}
We show that the \(L^2\) boundedness of mixed commutators of the Riesz transforms does not extend to general Calder\'on-Zygmund operators. Among homogeneous singular integrals with smooth real odd kernels, we prove that such an extension holds precisely for linear combinations of the Riesz transforms.
\end{abstract}
\maketitle

\section{Introduction and main results}\label{sec:intro}

The study of commutators of singular integral operators has a long history in harmonic analysis. Given a locally integrable function \(b\) and a Calder\'on-Zygmund operator \(T\), the commutator of \(b\) and \(T\) is defined by
\[
[b,T]f=bTf-T(bf).
\]
A fundamental result of Coifman, Rochberg and Weiss \cite{CRW76} asserts that, for \(1<p<\infty\), the boundedness of \([b,R_j]\) on \(L^p(\mathbb R^d)\) for all \(1\leq j\leq d\) implies that \(b\in\mathrm{BMO}(\mathbb R^d)\), where \(R_j\) denotes the \(j\)-th Riesz transform. On the other hand, the $\mathrm{BMO}$ condition on \(b\) guarantees the boundedness of \([b,T]\) on \(L^p(\mathbb R^d)\) for every Calder\'on-Zygmund operator \(T\) with a Dini-continuous kernel (see also \cite{LORR17}). Consequently, the boundedness of the commutators of the Riesz transforms implies that of a much larger class of commutators.

In fact, Janson \cite{Janson78} showed that the boundedness of a single commutator \([b,T]\), with \(T\) a nontrivial homogeneous singular integral operator with a smooth kernel, already implies that \(b\in\mathrm{BMO}(\mathbb R^d)\). Thus, within this class of operators, the boundedness of the commutator is independent of the particular choice of the kernel. Hyt\"onen~\cite{Hyt21} extended the
necessity of the BMO condition to nondegenerate Calder\'on-Zygmund
operators.

For a nontrivial homogeneous singular integral $T$ with a smooth
real-valued kernel and a real-valued symbol $b$, the boundedness of
$[b,[b,T]]$ on $L^p(\mathbb R^d)$ is again equivalent to
$b\in\mathrm{BMO}(\mathbb R^d)$
(see Lerner, Ombrosi and Rivera-R\'ios~\cite[Theorem~1.1]{LORR19}).
Using their complex median method, J. Li and K. Li~\cite[Theorem~1.2]{LL26}
extended the necessity of the BMO condition to iterated commutators
of arbitrary order with a single complex-valued symbol.
In this paper, we allow the two symbols to differ and consider
mixed commutators of the form
\[
    \mathcal C_{b,c}T=[b,[c,T]],
\]
where $b$ and $c$ are two real-valued functions. It is well known that the individual conditions \(b,c\in\mathrm{BMO}(\mathbb R^d)\) are sufficient for the boundedness of \(\mathcal C_{b,c}T\) on \(L^p(\mathbb R^d)\), \(1<p<\infty\), for Calder\'on-Zygmund operators \(T\) (see, for instance, \cite{CRW76,PTG02}). These conditions are clearly far from necessary, as can be seen by taking one of the symbols to be constant. This observation naturally leads to the search for a joint condition on the pair \((b,c)\).

In this direction, Hyt\"onen, Li and Oikari \cite{HLO} initiated a systematic study of mixed commutators under joint conditions on the symbols. They obtained necessary conditions for the \(L^2(\mathbb R^d)\) boundedness of the mixed commutators of the Riesz transforms and sufficient conditions for general Calder\'on-Zygmund operators in terms of joint oscillations of the two symbols. The two sets of conditions differ in their integrability exponents. Hyt\"onen, Li and Oikari \cite{HLO} also established a more general sufficient condition involving Orlicz norms and conjectured its necessity for the Hilbert transform. Using convex body domination, Hyt\"onen \cite{Hyt24} obtained another sufficient condition in terms of the product \((b(x)-b(y))(c(x)-c(y))\). The conjecture in \cite{HLO} was recently disproved independently by Takesako \cite{Takesako26} and Wu \cite{Wu}. Moreover, Wu \cite{Wu} obtained two-sided estimates in terms of positive sparse tests, strictly improving both the necessary and the sufficient conditions in \cite{Wu}. Nevertheless, the examples
in~\cite[Theorem~1.16]{Wu} show that neither test characterizes
the boundedness of the mixed commutators of the Riesz transforms.

The results for commutators with a single symbol suggest the following question. Suppose that \(\mathcal C_{b,c}R_j\) is bounded on \(L^2(\mathbb R^d)\) for every \(1\leq j\leq d\). Does it follow that \(\mathcal C_{b,c}T\) is bounded on \(L^2(\mathbb R^d)\) for every Calderón-Zygmund operator \(T\)?

In this paper, we give a negative answer to this question for every $d\geq 2$, even within the class of homogeneous singular integral operators with smooth odd kernels. In fact, we completely characterize those operators in this class for which the above implication holds.

To state our main result, let \(\Omega\in C^\infty(\sph;\mathbb R)\) be an odd function and define
\[
T_\Omega f(x)
=\operatorname{p.v.}\int_{\mathbb R^d}
\Omega\left(\frac{x-y}{|x-y|}\right)
\frac{1}{|x-y|^d}f(y)\,dy.
\]
We omit the dimensional normalization constants and write \(R_j=T_{\pi_j}\), where \(\pi_j(\theta)=\theta_j\). Throughout the paper, we assume that \(b,c\) are real-valued functions satisfying \(b,c,bc\in L_{\mathrm{loc}}^2(\mathbb R^d)\).

\begin{thm}\label{thm:main}
 Let \(d\geq 1\) and let \(\Omega\in C^\infty(\sph;\mathbb R)\) be odd. The following statements are equivalent.
 \begin{enumerate}[label=(\roman*)]
  \item For every pair of symbols \(b,c\), the boundedness of \([b,[c,R_j]]\) on \(L^2(\mathbb R^d)\) for all \(1\leq j\leq d\) implies the boundedness of \([b,[c,T_\Omega]]\) on \(L^2(\mathbb R^d)\).

\item There exists \(a\in\mathbb R^d\) such that
\[
\Omega(\theta)=a\cdot\theta,\qquad \theta\in \sph.
\]
 \end{enumerate}
Moreover, for each \(d\geq2\), there exists a single pair of nonnegative functions
\[
b,c\in C^\infty(\mathbb R^d)\cap L^2(\mathbb R^d)
\]
with disjoint closed supports, depending only on \(d\), such that for every smooth real-valued odd function \(\Omega\), the mixed commutator \([b,[c,T_\Omega]]\) is compact on \(L^2(\mathbb R^d)\) if (ii) holds and unbounded on \(L^2(\mathbb R^d)\) otherwise.
\end{thm}

\begin{rem}
When \(d=1\), every odd function \(\Omega\) on \(\mathbb{S}^0=\{-1,1\}\) satisfies
\[
\Omega(\theta)=\Omega(1)\theta.
\]
Consequently, \(T_\Omega=\Omega(1)H\), where \(H\) denotes the Hilbert transform. Thus, Theorem \ref{thm:main} is trivial in dimension one. In what follows, we assume that \(d\geq2\).
\end{rem}
\begin{rem}
  An immediate consequence of Theorem \ref{thm:main} is that there is no joint condition on the symbols \(b\) and \(c\) that is both necessary for the \(L^2\) boundedness of the mixed commutators of all the Riesz transforms and sufficient for the \(L^2\) boundedness of the mixed commutators of all Calder\'on-Zygmund operators. This remains true even if one restricts attention to nonnegative smooth symbols with disjoint closed supports.
\end{rem}
\subsection*{Idea of the proof} The implication (ii) \(\Rightarrow\) (i) follows immediately from the linearity of the commutator in the underlying operator. The main difficulty lies in proving the converse. Our strategy is to construct a pair of symbols \(b,c\) for which the boundedness of the mixed commutator depends explicitly on the angular part of the kernel.

More precisely, fix a finitely supported probability measure \(\nu\) on \(\sph\). For each positive integer \(n\), we construct a pair of nonnegative functions \(b_n,c_n\in C_c^\infty(\mathbb R^d)\) with disjoint supports, independent of \(\Omega\), such that
\begin{align}\label{eq:1}
\left|
\|\mathcal C_{b_n,c_n}T_\Omega\|_{L^2\to L^2}
-\sqrt n\left|\int_{\sph}\Omega\,d\nu\right|
\right|
\leq 2\|\Omega\|_{C^1}.
\end{align}
The key observation is that if \(\nu\) has barycenter zero, that is,
\[
\int_{\sph}\theta\,d\nu(\theta)=0,
\]
then
\[
\sup_{n\geq1}
\|\mathcal C_{b_n,c_n}R_j\|_{L^2\to L^2}
<\infty,\qquad 1\leq j\leq d,
\]
whereas
\[
\|\mathcal C_{b_n,c_n}T_\Omega\|_{L^2\to L^2}
\longrightarrow\infty
\]
whenever \(\int_{\sph}\Omega\,d\nu\neq0\).

The construction of the symbols \(b_n\) and \(c_n\) is inspired by the Cantor-type constructions of Lacey, Sawyer and Uriarte-Tuero \cite{LSU} in the study of the two-weight Hilbert transform and their subsequent adaptation by Wu \cite[Section 6]{Wu} to mixed commutators. In the latter work, the cancellation of a fixed kernel is controlled by varying the location of the masses in the gaps of a Cantor set. In our construction, one symbol is supported near the center of each parent ball, while the locations and masses of the children are determined by the prescribed probability measure \(\nu\). This allows us to distinguish different kernels through their angular averages with respect to \(\nu\).
\subsection*{A reduction for disjointly supported symbols} Before proceeding to the construction, we recall the precise meaning of the boundedness of mixed commutators and establish an elementary reduction that will be used throughout the paper.

For a bounded linear operator \(T\) on \(L^2(\mathbb R^d)\) and real-valued functions \(b,c\) satisfying \(b,c,bc\in L^2_{\mathrm{loc}}(\mathbb R^d)\), we define the mixed commutator \(\mathcal C_{b,c}T\) in the sense of forms by
\[
\begin{aligned}
\langle\mathcal C_{b,c}Tf,g\rangle
=\langle Tf,bcg\rangle-\langle T(cf),bg\rangle-\langle T(bf),cg\rangle+\langle T(bcf),g\rangle
\end{aligned}
\]
for all bounded, compactly supported functions \(f,g\). We say that \(\mathcal C_{b,c}T\) is bounded on \(L^2(\mathbb R^d)\) if there exists a constant \(C>0\) such that
\[
|\langle\mathcal C_{b,c}Tf,g\rangle|
\leq C\|f\|_2\|g\|_2
\]
for all such \(f,g\). In this case, the form extends uniquely to a bounded operator on \(L^2(\mathbb R^d)\). For a bounded measurable function \(b\), we denote by \(M_b\) the multiplication operator defined by \(M_bf=bf\).

When \(bc=0\) almost everywhere, the first and last terms in the above expansion vanish. Moreover, since \(\Omega\) is real-valued and odd, we have \(T_\Omega^*=-T_\Omega\). These two observations allow us to reduce the study of mixed commutators to that of a single operator, as shown in the following lemma.

\begin{lem}\label{lem:reduction}
Let $T$ be a bounded operator on $L^2(\R^d)$ satisfying $T^*=-T$, and let $b,c$ be bounded real functions with $bc=0$.
Then 
\begin{equation*}
 \lVert \mc T\rVert_{L^2\to L^2}=\lVert M_bTM_c\rVert_{L^2\to L^2}.
\end{equation*}
Moreover, if \(T=T_\Omega\) and \(b,c\) have disjoint compact supports, then \(\mathcal C_{b,c}T_\Omega\) is a Hilbert-Schmidt operator.
\end{lem}
\begin{proof}
Set \(A=M_bTM_c\). Since \(bc=0\) and \(T^*=-T\), we have
\[
\mathcal C_{b,c}T
=-M_bTM_c-M_cTM_b
=-A+A^*.
\]
Let \(E=\{b\neq0\}\) and \(F=\{c\neq0\}\). Since \(E\) and \(F\) are disjoint up to a null set, the ranges of \(A\) and \(A^*\) are orthogonal. Consequently,
\[
\begin{aligned}
\|\mathcal C_{b,c}Tf\|_2^2
=\|Af\|_2^2+\|A^*f\|_2^2&=\|A(f\mathbf 1_F)\|_2^2
 +\|A^*(f\mathbf 1_E)\|_2^2\\
&\leq \|A\|_{L^2\to L^2}^2
\left(\|f\mathbf 1_F\|_2^2
+\|f\mathbf 1_E\|_2^2\right)\leq \|A\|_{L^2\to L^2}^2\|f\|_2^2.
\end{aligned}
\]
The reverse inequality follows immediately from the first equality.

Finally, suppose that \(T=T_\Omega\) and that \(b,c\) have disjoint compact supports. Set
\[
\delta=\operatorname{dist}(\operatorname{supp}b,
\operatorname{supp}c)>0.
\]
The integral kernel of \(A\) is given by
\[
K_A(x,y)=b(x)\Omega\Big(\frac{x-y}{|x-y|}\Big)
\frac{c(y)}{|x-y|^d}.
\]
Hence,
\[
\begin{aligned}
\|K_A\|_{L^2(\mathbb R^{2d})}^2
&=\iint_{\mathbb R^{2d}}
\Big|b(x)\Omega\Big(\frac{x-y}{|x-y|}\Big)
\frac{c(y)}{|x-y|^d}\Big|^2\,dx\,dy\leq \delta^{-2d}\|\Omega\|_\infty^2
\|b\|_2^2\|c\|_2^2<\infty.
\end{aligned}
\]
Thus \(A\) is Hilbert-Schmidt, and so is
\(\mathcal C_{b,c}T_\Omega=-A+A^*\).
\end{proof}
The remainder of the paper is organized as follows. In Section 2, we establish the key estimate \eqref{eq:1} by means of a Cantor-type construction. In Section 3, we combine suitably rescaled and translated copies of these constructions to obtain a single pair of symbols and complete the proof of Theorem \ref{thm:main}.
\section{A Cantor-type construction}\label{sec:construction}
The aim of this section is to establish the following proposition.
\begin{prop}\label{prop1}
  Let \(d\geq 2\) and let \(\nu\) be a finitely supported probability measure on \(\sph\). For every positive integer \(n\), there exist nonnegative functions
\[
b_n,c_n\in C_c^\infty(B(0,1))
\]
with disjoint supports satisfying
\[
\|b_n\|_2\leq1,\qquad \|c_n\|_2=1,
\]
such that for every smooth real-valued odd function \(\Omega\) on \(\sph\),
\[
\left|
\|C_{b_n,c_n}T_\Omega\|_{L^2\to L^2}
-\sqrt n\left|\int_{\sph}\Omega\,d\nu\right|
\right|
\leq 2\|\Omega\|_{C^1}.
\]
Here and throughout the paper,
\[
\|\Omega\|_{C^1}
:=\|\Omega\|_\infty
+\|\nabla_{\sph}\Omega\|_\infty.
\]
\end{prop}

\begin{proof}
  Write
\[
\nu=\sum_{i=1}^m p_i\delta_{v_i},
\]
where \(v_1,\ldots,v_m\in \sph\) are distinct and \(p_i>0\) satisfy \(\sum_{i=1}^m p_i=1\).
By Lemma \ref{lem:reduction}, it suffices to study the operator
\[
A=M_bT_\Omega M_c.
\]
To motivate the construction, suppose that \(b,c\) are nonnegative functions with disjoint compact supports and \(\|c\|_2=1\). Testing \(A\) on \(c\), we obtain
\[
Ac(x)=b(x)T_\Omega(c^2)(x)
=b(x)\int_{\mathbb R^d}\Omega\Big(\frac{x-y}{|x-y|}\Big)
\frac{c(y)^2}{|x-y|^d}\,dy.
\]
Observe that $c(y)^2\,dy$ is a probability measure.
If we concentrate a mass $p_i$ near $-v_i/2$
for each $i$, then for $x$ near the origin we expect $Ac(x)$ to behave like
\[
 2^d b(x)\sum_{i=1}^m p_i\Omega(v_i)
=2^d b(x)\int_{\sph}\Omega\,d\nu.
\]
The idea is to reproduce this angular average at each generation of a Cantor-type construction so that the contributions from different generations accumulate in the squared \(L^2\) norm.

\medskip
\noindent\textbf{Step 1. Construction of the symbols.} 
Let $\rho>0$ be sufficiently small, to be chosen later,
and set $L_k=\rho^k$ for $0\leq k\leq n$. We construct recursively a sequence of finite families
of balls $\mathcal J_0,\ldots,\mathcal J_n$.
Start with
\[
\mathcal J_0=\{B(0,1)\}.
\]
Given $I=B(x_I,L_k)\in\mathcal J_k$, $0\leq k<n$,
define
\[
I_i=B\left(x_I-\frac{L_k}{2}v_i,L_{k+1}\right),
\qquad i=1,\ldots,m,
\]
and
\[
W_I=B(x_I,L_{k+1}).
\]
Set
\[
\mathcal J_{k+1}
=\{I_i:I\in\mathcal J_k,\ 1\leq i\leq m\}.
\]
Since the directions $v_i$ are distinct, we may choose
$\rho$ sufficiently small so that the closures of
$W_I,I_1,\ldots,I_m$ are pairwise disjoint and contained
in $I$. Since only the children \(I_1,\ldots,I_m\) are further subdivided, the balls \(W_I\) arising from all generations are pairwise disjoint. Moreover, any two balls in \(\bigcup_{k=0}^n\mathcal J_k\) are either disjoint or nested.

We next distribute a unit mass among these balls according to the prescribed probabilities \(p_1,\ldots,p_m\). More precisely, assign to each ball \(I\) a mass \(s_I\) recursively by
\[
s_{B(0,1)}=1,\qquad s_{I_i}=p_i s_I.
\]
Thus
\[
\sum_{i=1}^m s_{I_i}=s_I
\]
and consequently
\[
\sum_{I\in\mathcal J_k}s_I=1,
\qquad 0\leq k\leq n.
\]
We now construct a nonnegative smooth function \(c_n\) such that
\[
\int_I c_n^2=s_I
\]
for every \(I\in\mathcal J_k\), \(0\leq k\leq n\). Fix a nonnegative function \(\psi\in C_c^\infty(B(0,1))\) with \(\|\psi\|_2=1\). For a ball \(B=B(x_B,r_B)\), write
\[
\psi_B(x)=r_B^{-d/2}
\psi\left(\frac{x-x_B}{r_B}\right),
\]
so that \(\|\psi_B\|_2=1\). Define
\[
c_n=\sum_{J\in\mathcal J_n}\sqrt{s_J}\,\psi_J.
\]
By the disjointness of the balls in \(\mathcal J_n\), for every \(I\in\mathcal J_k\) we have
\[
\int_I c_n^2
=\sum_{\substack{J\in\mathcal J_n\\J\subseteq I}}s_J
=s_I.
\]
In particular, \(\|c_n\|_2=1\). To motivate the choice of \(b_n\), we first give a heuristic argument. Fix \(I\in\mathcal J_k\), \(0\leq k<n\), and consider the contribution of \(I\) to \(T_\Omega(c_n^2)(x)\) for \(x\in W_I\). Write 
\[
T_\Omega(c_n^2\mathbf 1_I)(x)=\sum_{i=1}^m\int_{I_i}\Omega\Big(\frac{x-y}{|x-y|}\Big)
\frac{c_n(y)^2}{|x-y|^d}\,dy.
\]
Since \(x-y\) is close to \(\frac{L_k}{2}v_i\) for \(y\in I_i\), we expect this expression to behave like
\[
\begin{aligned}
\sum_{i=1}^m \left(\frac{L_k}{2}\right)^{-d}\Omega(v_i)s_{I_i}=\left(\frac{L_k}{2}\right)^{-d}
s_I\int_{S^{d-1}}\Omega\,d\nu.
\end{aligned}
\]
We will make this approximation precise in Step 2.

Since \(\sum_{I\in\mathcal J_k}s_I=1\) for every \(k\), it is natural to choose \(b_I\) so that
\[
\|b_I\|_2\left(\frac{L_k}{2}\right)^{-d}s_I
=\sqrt{s_I}.
\]
Accordingly, we define
\[
b_I=\frac{(L_k/2)^d}{\sqrt{s_I}}\psi_{W_I},
\qquad
b_n=\sum_{k=0}^{n-1}\sum_{I\in\mathcal J_k}b_I.
\]
By construction, \(b_n,c_n\in C_c^\infty(B(0,1))\) are nonnegative and have disjoint supports. To estimate the \(L^2\) norm of \(b_n\), set
\[
\Lambda=\sum_{i=1}^m p_i^{-1}.
\]
The recursive definition of the masses gives
\[
\sum_{I\in\mathcal J_k}s_I^{-1}=\Lambda^k.
\]
Hence, since the balls \(W_I\) are pairwise disjoint, we have
\[
\begin{aligned}
\|b_n\|_2^2=\sum_{k=0}^{n-1}\sum_{I\in\mathcal J_k}
\frac{(L_k/2)^{2d}}{s_I}=2^{-2d}\sum_{k=0}^{n-1}
(\rho^{2d}\Lambda)^k\leq 2^{1-2d}\leq1,
\end{aligned}
\]
provided that \(\rho^{2d}\Lambda\leq1/2\). This completes the construction of the symbols.

\medskip
\noindent\textbf{Step 2. Approximation by a finite-rank operator.} Let
\[
A_n=M_{b_n}T_\Omega M_{c_n}.
\]
For \(I\in\mathcal J_k\), \(0\leq k<n\), and \(x\in W_I\), we have
\[
\begin{aligned}
A_nf(x)
={}&b_I(x)\sum_{i=1}^m
\int_{I_i}\Omega\Big(\frac{x-y}{|x-y|}\Big)
\frac{c_n(y)f(y)}{|x-y|^d}\,dy+b_I(x)\int_{I^c}\Omega\Big(\frac{x-y}{|x-y|}\Big)
\frac{c_n(y)f(y)}{|x-y|^d}\,dy.
\end{aligned}
\]
We approximate the first term by replacing $\Omega\big(\frac{x-y}{|x-y|}\big)
\frac{1}{|x-y|^d}$ on each \(I_i\) by
\[
\left(\frac{L_k}{2}\right)^{-d}\Omega(v_i),
\]
and discard the second term. This leads to a finite-rank operator
\[
M_nf(x)
=\sum_{k=0}^{n-1}\sum_{I\in\mathcal J_k}
\frac{\psi_{W_I}(x)}{\sqrt{s_I}}
\sum_{i=1}^m\Omega(v_i)
\int_{I_i}c_n(y)f(y)\,dy.
\]
We claim that, for sufficiently small \(\rho=\rho(n,\nu)>0\),
\[
\|A_n-M_n\|_{2\to2}
\leq 2^{-n}\|\Omega\|_{C^1}.
\]
Indeed, fix \(I\in\mathcal J_k\), \(0\leq k<n\). For \(x\in W_I\), we have
\[
\begin{aligned}
(A_n-M_n)f(x)&=b_I(x)\sum_{i=1}^m\int_{I_i}
\left[
\Omega\Big(\frac{x-y}{|x-y|}\Big)\frac{1}{|x-y|^d}
-\Omega(v_i)\Big(\frac{2}{L_k}\Big)^d
\right]c_n(y)f(y)\,dy\\
&\hspace*{3cm}+b_I(x)\int_{I^c}
\Omega\Big(\frac{x-y}{|x-y|}\Big)
\frac{c_n(y)f(y)}{|x-y|^d}\,dy.
\end{aligned}
\]
We estimate the two terms separately. For \(x\in W_I\) and \(y\in I_i\), we have
\[
\left|(x-y)-\frac{L_k}{2}v_i\right|
\leq 2\rho L_k.
\]
Hence, for sufficiently small \(\rho\),
\[
|x-y|\sim L_k
\]
and
\[
\left|\frac{x-y}{|x-y|}-v_i\right|
\leq\frac4{L_k}
\left|(x-y)-\frac{L_k}{2}v_i\right|
\leq8\rho.
\]
It follows that
\[
\begin{aligned}
\left|
\Omega\Big(\frac{x-y}{|x-y|}\Big)\frac1{|x-y|^d}
-\Omega(v_i)\Big(\frac2{L_k}\Big)^d
\right|&\leq\frac1{|x-y|^d}
\left|\Omega\Big(\frac{x-y}{|x-y|}\Big)-\Omega(v_i)\right|\\
&\quad+|\Omega(v_i)|
\left|\frac1{|x-y|^d}-\Big(\frac2{L_k}\Big)^d\right|\\
&\lesssim_d\rho L_k^{-d}\|\Omega\|_{C^1}.
\end{aligned}
\]
Hence, by the Cauchy-Schwarz inequality, the absolute value of the first term is bounded by a constant multiple of
\[
\begin{aligned}
\rho L_k^{-d}\|\Omega\|_{C^1}
b_I(x)\int_I c_n(y)|f(y)|\,dy&\leq\rho L_k^{-d}\|\Omega\|_{C^1}
b_I(x)\sqrt{s_I}\|f\mathbf1_I\|_2\\
&=2^{-d}\rho\|\Omega\|_{C^1}
\psi_{W_I}(x)\|f\mathbf1_I\|_2.
\end{aligned}
\]
We now turn to the second term. When \(k=0\), this term vanishes. Suppose that \(k\geq1\). For \(x\in W_I\) and \(y\in\operatorname{supp}c_n\setminus I\), the points \(x\) and \(y\) belong to two distinct children of some common ancestor of generation \(\ell<k\). Since the directions \(v_1,\ldots,v_m\) are distinct, for sufficiently small \(\rho\), we have
\[
|x-y|\gtrsim_\nu L_\ell
\geq L_{k-1}=\rho^{-1}L_k.
\]
Consequently,
\[
\left|\Omega\Big(\frac{x-y}{|x-y|}\Big)
\frac1{|x-y|^d}\right|
\lesssim_{d,\nu}\rho^d L_k^{-d}\|\Omega\|_\infty.
\]
By the Cauchy-Schwarz inequality and the fact that \(\|c_n\|_2=1\), we obtain
\[
\begin{aligned}
\left|b_I(x)\int_{I^c}
\Omega\Big(\frac{x-y}{|x-y|}\Big)
\frac{c_n(y)f(y)}{|x-y|^d}\,dy\right|&\lesssim_{d,\nu}
\rho^dL_k^{-d}\|\Omega\|_\infty
b_I(x)\int_{I^c}c_n(y)|f(y)|\,dy\\
&\lesssim_{d,\nu}
\frac{\rho^d}{\sqrt{s_I}}\|\Omega\|_\infty
\psi_{W_I}(x)\|f\|_2.
\end{aligned}
\]
Combining the estimates for the two terms, we obtain, for \(x\in W_I\),
\[
\begin{aligned}
|(A_n-M_n)f(x)|
\lesssim_{d,\nu}
\|\Omega\|_{C^1}\psi_{W_I}(x)
\left(
\rho\|f\mathbf1_I\|_2+
\frac{\rho^d}{\sqrt{s_I}}\|f\|_2
\right).
\end{aligned}
\]
Since \(\|\psi_{W_I}\|_2=1\) and the balls \(W_I\) are pairwise disjoint, we have
\[
\begin{aligned}
\|(A_n-M_n)f\|_2^2
&=\sum_{k=0}^{n-1}\sum_{I\in\mathcal J_k}
\|(A_n-M_n)f\|_{L^2(W_I)}^2\\
&\lesssim_{d,\nu}\|\Omega\|_{C^1}^2
\sum_{k=0}^{n-1}\sum_{I\in\mathcal J_k}
\left(
\rho^2\|f\mathbf1_I\|_2^2
+\frac{\rho^{2d}}{s_I}\|f\|_2^2
\right).
\end{aligned}
\]
For each \(0\leq k<n\), the balls in \(\mathcal J_k\) are pairwise disjoint, so that
\[
\sum_{I\in\mathcal J_k}\|f\mathbf1_I\|_2^2
\leq\|f\|_2^2.
\]
Recalling also that $\sum_{I\in\mathcal J_k}s_I^{-1}=\Lambda^k$, we obtain
\[
\begin{aligned}
\|(A_n-M_n)f\|_2^2
&\lesssim_{d,\nu}\|\Omega\|_{C^1}^2
\sum_{k=0}^{n-1}
\left(\rho^2+\rho^{2d}\Lambda^k\right)\|f\|_2^2\\
&\lesssim_{d,\nu}\|\Omega\|_{C^1}^2
\left(n\rho^2+\rho^{2d}\sum_{k=0}^{n-1}\Lambda^k\right)
\|f\|_2^2.
\end{aligned}
\]
 Since \(n\) and \(\nu\) are fixed, we may choose \(\rho>0\) sufficiently small, independently of \(\Omega\), so that
\[
\|A_n-M_n\|_{2\to2}
\leq 2^{-n}\|\Omega\|_{C^1}.
\]

\medskip
\noindent\textbf{Step 3. Estimates for the finite-rank operator.} 
We now estimate the \(L^2\) operator norm of \(M_n\). Set
\[
\mu:=\int_{S^{d-1}}\Omega\,d\nu
=\sum_{i=1}^m p_i\Omega(v_i).
\]
We first establish the lower bound by testing \(M_n\) on \(c_n\). Since $\int_{I_i}c_n^2=s_{I_i}=p_i s_I$,
we have
\[
\begin{aligned}
M_nc_n
&=\sum_{k=0}^{n-1}\sum_{I\in\mathcal J_k}
\frac{\psi_{W_I}}{\sqrt{s_I}}
\sum_{i=1}^m\Omega(v_i)p_i s_I=\mu\sum_{k=0}^{n-1}\sum_{I\in\mathcal J_k}
\sqrt{s_I}\psi_{W_I}.
\end{aligned}
\]
By the orthonormality of the functions \(\psi_{W_I}\),
\[
\|M_nc_n\|_2^2
=|\mu|^2\sum_{k=0}^{n-1}
\sum_{I\in\mathcal J_k}s_I
=n|\mu|^2.
\]
As \(\|c_n\|_2=1\), it follows that
\[
\|M_n\|_{2\to2}\geq\sqrt n\,|\mu|.
\]
To prove the upper bound, we decompose
\[
\Omega(v_i)=\mu+(\Omega(v_i)-\mu)
\]
and write accordingly
\[
M_n=\mu P_n+Q_n,
\]
where
\[
P_nf=\sum_{k=0}^{n-1}\sum_{I\in\mathcal J_k}
\frac{\psi_{W_I}}{\sqrt{s_I}}
\int_I c_n(y)f(y)\,dy
\]
and
\[
Q_nf=\sum_{k=0}^{n-1}\sum_{I\in\mathcal J_k}
\frac{\psi_{W_I}}{\sqrt{s_I}}
\sum_{i=1}^m(\Omega(v_i)-\mu)
\int_{I_i}c_n(y)f(y)\,dy.
\]
We shall show that
\[
\|P_n\|_{2\to2}\leq\sqrt n,
\qquad
\|Q_n\|_{2\to2}\leq\|\Omega\|_\infty.
\]
By orthonormality and the Cauchy-Schwarz inequality,
\[
\begin{aligned}
\|P_nf\|_2^2
&=\sum_{k=0}^{n-1}\sum_{I\in\mathcal J_k}
\frac1{s_I}\left|\int_I c_nf\right|^2\leq\sum_{k=0}^{n-1}\sum_{I\in\mathcal J_k}
\frac1{s_I}\int_I c_n^2\int_I|f|^2\\
&=\sum_{k=0}^{n-1}\sum_{I\in\mathcal J_k}
\int_I|f|^2\leq n\|f\|_2^2.
\end{aligned}
\]
Hence \(\|P_n\|_{2\to2}\leq\sqrt n\).

We now turn to \(Q_n\). To obtain a bound independent of \(n\), we exploit the cancellation
\[
\sum_{i=1}^m p_i(\Omega(v_i)-\mu)=0.
\]
 For \(I\in\mathcal J_k\), $0\leq k<n$, define
\[
h_I=\frac{c_n}{\sqrt{s_I}}
\sum_{i=1}^m(\Omega(v_i)-\mu)\mathbf1_{I_i}.
\]
Then
\[
Q_nf=\sum_{k=0}^{n-1}\sum_{I\in\mathcal J_k}
\psi_{W_I}\langle f,h_I\rangle.
\]
The crucial observation is that the functions \(h_I\) are pairwise orthogonal. Indeed, for each \(I\in\mathcal J_k\), we have
\[
\begin{aligned}
\langle c_n,h_I\rangle
&=\frac1{\sqrt{s_I}}
\sum_{i=1}^m(\Omega(v_i)-\mu)\int_{I_i}c_n^2=\sqrt{s_I}\sum_{i=1}^mp_i(\Omega(v_i)-\mu)=0.
\end{aligned}
\]
Let \(I,J\in\bigcup_{k=0}^{n-1}\mathcal J_k\) be distinct. Then \(I\) and \(J\) are either disjoint or nested. In the former case, \(h_I\) and \(h_J\) have disjoint supports. In the latter case, we may assume without loss of generality that \(J\subsetneq I\). Then \(J\subseteq I_i\) for some \(1\leq i\leq m\). Consequently, \(h_I\) is a constant multiple of \(c_n\) on \(J\), and hence
\[
\langle h_I,h_J\rangle
=\frac{\Omega(v_i)-\mu}{\sqrt{s_I}}
\langle c_n,h_J\rangle=0.
\]
Moreover,
\[
\begin{aligned}
\|h_I\|_2^2
=\sum_{i=1}^mp_i|\Omega(v_i)-\mu|^2=\sum_{i=1}^mp_i|\Omega(v_i)|^2-|\mu|^2\leq\|\Omega\|_\infty^2.
\end{aligned}
\]
Therefore, by Bessel's inequality,
\[
\|Q_nf\|_2^2
=\sum_{k=0}^{n-1}\sum_{I\in\mathcal J_k}
|\langle f,h_I\rangle|^2
\leq\|\Omega\|_\infty^2\|f\|_2^2.
\]
Combining the above estimates, we obtain
\[
\sqrt n|\mu|
\leq\|M_n\|_{2\to2}
\leq\sqrt n|\mu|+\|\Omega\|_\infty.
\]
Finally, the approximation established in Step 2 yields
\[
\begin{aligned}
\left|\|A_n\|_{2\to2}-\sqrt n|\mu|\right|
\leq\|A_n-M_n\|_{2\to2}+\|\Omega\|_\infty\leq2^{-n}\|\Omega\|_{C^1}+\|\Omega\|_\infty\leq 2\|\Omega\|_{C^1}.
\end{aligned}
\]
This completes the proof. 
\end{proof}

\section{Proof of the main theorem}\label{sec:proof}

Proposition \ref{prop1} provides a sequence of pairs of symbols for which the norms of the corresponding mixed commutators are governed by the angular averages of the kernels with respect to a prescribed probability measure. To prove Theorem \ref{thm:main}, we need to construct a single pair of symbols that works simultaneously for all smooth real-valued odd functions \(\Omega\).

To this end, we combine suitably translated and rescaled copies of the construction in Section \ref{sec:construction} associated with a countable family of probability measures. The following lemma is the main ingredient in the proof of Theorem \ref{thm:main}.

\begin{lem}\label{lem:glue}
Let \((\nu_j)_{j\in J}\) be a nonempty finite or countable family of finitely supported probability measures on \(\sph\). Then there exist nonnegative functions
\[
b,c\in C^\infty(\mathbb R^d)\cap L^2(\mathbb R^d)
\]
with disjoint closed supports such that, for every smooth real-valued odd function \(\Omega\) on \(\sph\), the following statements hold.
\begin{enumerate}[label=(\roman*)]
  \item If
\[
\int_{\sph}\Omega\,d\nu_j=0
\qquad\text{for every }j\in J,
\]
then \(\mathcal C_{b,c}T_\Omega\) is compact on \(L^2(\mathbb R^d)\).
\item Otherwise, \(\mathcal C_{b,c}T_\Omega\) is unbounded on \(L^2(\mathbb R^d)\).
\end{enumerate}
\end{lem}
\begin{proof}
Choose a sequence \((j_n)_{n\geq1}\) in \(J\) such that every \(j\in J\) occurs infinitely often. Set \(N_n=2^{6n}\) and \(t_n=2^{-n}\), so that
\[
\sum_{n=1}^\infty t_n^2<\infty,
\qquad
t_n^2\sqrt{N_n}\longrightarrow\infty.
\]
Applying Proposition \ref{prop1} to the pair \((\nu_{j_n},N_n)\), we obtain nonnegative functions 
\[
b_n,c_n\in C_c^\infty(B(0,1))
\]
with disjoint supports and
\[
\|b_n\|_2,\|c_n\|_2\leq1
\]
such that, for every smooth real-valued odd function \(\Omega\) on \(\sph\)
\[
\left|
\|\mathcal C_{b_n,c_n}T_\Omega\|_{2\to2}
-\sqrt{N_n}\left|\int_{\sph}\Omega\,d\nu_{j_n}\right|
\right|
\leq2\|\Omega\|_{C^1}.
\]
Let \(e_1,\ldots,e_d\) denote the standard basis of \(\mathbb R^d\). For each \(n\geq1\), set \(z_n=5ne_1\) and \(B_n=B(z_n,1)\). Define
\[
b(x)=\sum_{n=1}^\infty t_nb_n(x-z_n),
\qquad
c(x)=\sum_{n=1}^\infty t_nc_n(x-z_n).
\]
By the choice of the balls \(B_n\), the functions \(b,c\) are nonnegative and smooth with disjoint closed supports. Moreover,
\[
\|b\|_2^2
=\sum_{n=1}^\infty t_n^2\|b_n\|_2^2
\leq\sum_{n=1}^\infty 2^{-2n}<\infty,
\]
and similarly \(c\in L^2(\mathbb R^d)\).
Fix a smooth real-valued odd function \(\Omega\) on \(S^{d-1}\). Let \(\Pi_n\) and \(U_n\) denote the orthogonal projection and the unitary translation on \(L^2(\mathbb R^d)\) given by
\[
\Pi_nf=\mathbf1_{B_n}f,
\qquad
(U_nf)(x)=f(x-z_n).
\]
Then
\[
b\mathbf1_{B_n}=t_nU_nb_n,
\qquad
c\mathbf1_{B_n}=t_nU_nc_n.
\]
By the translation invariance of \(T_\Omega\), we have, in the sense of forms,
\[
S_n:=\Pi_n(\mathcal C_{b,c}T_\Omega)\Pi_n
=t_n^2U_n(\mathcal C_{b_n,c_n}T_\Omega)U_n^*.
\]
In particular, each \(S_n\) is compact by Lemma \ref{lem:reduction}, and
\[
\|S_n\|_{2\to2}
=t_n^2\|\mathcal C_{b_n,c_n}T_\Omega\|_{2\to2}.
\]
Consequently,
\begin{align}\label{eq:3}
\left|
\|S_n\|_{2\to2}
-t_n^2\sqrt{N_n}
\left|\int_{\sph}\Omega\,d\nu_{j_n}\right|
\right|
\leq2t_n^2\|\Omega\|_{C^1}.
\end{align}
Suppose first that
\[
\int_{S^{d-1}}\Omega\,d\nu_j\neq0
\]
for some \(j\in J\). By the choice of the sequence \((j_n)_{n\geq1}\), there exists a subsequence \(n_k\to\infty\) such that \(j_{n_k}=j\). Then
\[
\begin{aligned}
\|S_{n_k}\|_{2\to2}
&\geq t_{n_k}^2\sqrt{N_{n_k}}
\left|\int_{\sph}\Omega\,d\nu_j\right|
-2t_{n_k}^2\|\Omega\|_{C^1}\longrightarrow\infty.
\end{aligned}
\]
This proves that \(\mathcal C_{b,c}T_\Omega\) is unbounded on \(L^2(\mathbb R^d)\).

Suppose now that
\[
\int_{S^{d-1}}\Omega\,d\nu_j=0
\qquad\text{for every }j\in J.
\]
It follows from \eqref{eq:3} that
\[
\|S_n\|_{2\to2}\leq 2t_n^2\|\Omega\|_{C^1}.
\]
Consequently,
\[
\sum_{n=1}^\infty\|S_n\|_{2\to2}
\leq 2\|\Omega\|_{C^1}\sum_{n=1}^\infty t_n^2
<\infty.
\]
Since each \(S_n\) is compact, the series
\[
S:=\sum_{n=1}^\infty S_n
\]
converges in operator norm to a compact operator.

It remains to consider the interactions between distinct balls. Set
\[
E=\bigcup_{n\neq k}(B_n\times B_k).
\]
We have, in the sense of forms,
\[
\mathcal C_{b,c}T_\Omega=S+V,
\]
where \(V\) is the integral operator with kernel
\[
\begin{aligned}
K_V(x,y)
=-\mathbf1_E(x,y)
\big(b(x)c(y)+c(x)b(y)\big)\Omega\Big(\frac{x-y}{|x-y|}\Big)
\frac{1}{|x-y|^d}.
\end{aligned}
\]
By the choice of the centers \(z_n\), we have
\[
|x-y|\geq |z_n-z_k|-2
=5|n-k|-2\geq3
\]
whenever \(x\in B_n\) and \(y\in B_k\) with \(n\neq k\).
Therefore, 
\[
\begin{aligned}
\|K_V\|_{L^2(\mathbb R^{2d})}^2
&\lesssim_d\|\Omega\|_\infty^2
\iint_{\mathbb R^{2d}}
|b(x)c(y)+c(x)b(y)|^2\,dx\,dy\\
&\lesssim_d\|\Omega\|_\infty^2
\|b\|_2^2\|c\|_2^2<\infty.
\end{aligned}
\]
Hence \(V\) is a Hilbert-Schmidt operator and is therefore compact. It follows that \(\mathcal C_{b,c}T_\Omega=S+V\) is compact on \(L^2(\mathbb R^d)\).
\end{proof}
To apply Lemma \ref{lem:glue} to the Riesz transforms, it suffices to choose probability measures with vanishing barycenter. Indeed, since \(\pi_j(\theta)=\theta_j\), we have
\[
\int_{S^{d-1}}\pi_j\,d\nu=0,
\qquad j=1,\ldots,d,
\]
whenever
\[
\int_{S^{d-1}}\theta\,d\nu(\theta)=0.
\]
We first illustrate this observation with a simple example involving a spherical harmonic of degree three.

\begin{exmp}
Consider the cubic spherical harmonic
\[
\Omega_3(\theta)=\theta_1^3-3\theta_1\theta_2^2.
\]
Since
\[
\Omega_3(\cos t,\sin t,0,\ldots,0)=\cos(3t),
\]
we choose
\[
v_k=\left(\cos\frac{2k\pi}{3},
\sin\frac{2k\pi}{3},0,\ldots,0\right),
\qquad k=0,1,2,
\]
and set
\[
\nu=\frac13\sum_{k=0}^2\delta_{v_k}.
\]
Clearly,
\[
\int_{S^{d-1}}\theta\,d\nu(\theta)
=\frac13\sum_{k=0}^2v_k=0,
\]
whereas
\[
\int_{S^{d-1}}\Omega_3\,d\nu
=\frac13\sum_{k=0}^2\cos(2k\pi)=1.
\]
Applying Lemma \ref{lem:glue} to the single measure \(\nu\), we obtain nonnegative functions
\[
b,c\in C^\infty(\mathbb R^d)\cap L^2(\mathbb R^d)
\]
with disjoint closed supports such that \(\mathcal C_{b,c}R_j\) is compact on \(L^2(\mathbb R^d)\) for every \(1\leq j\leq d\), whereas \(\mathcal C_{b,c}T_{\Omega_3}\) is unbounded on \(L^2(\mathbb R^d)\).
\end{exmp}
\begin{proof}[Proof of Theorem~\ref{thm:main}]
The implication (ii) \(\Rightarrow\) (i) follows immediately from the identity
\[
T_\Omega=\sum_{j=1}^da_jR_j
\]
whenever \(\Omega(\theta)=a\cdot\theta\).

We prove the converse together with the simultaneous assertion. Let \(E\) be a countable dense subset of \(\sph\) containing the standard basis vectors \(e_1,\ldots,e_d\).
Observe that \(\Omega\) is the restriction of a linear function to \(\sph\) if and only if
\[
\Omega(\theta)=\sum_{j=1}^d\theta_j\Omega(e_j),
\qquad \theta\in \sph.
\]
By continuity, it suffices to verify this identity for every \(\theta\in E\).

To express the difference between the two sides as an angular average, we use the oddness of \(\Omega\) to write
\[
-\xi_j\Omega(e_j)
=|\xi_j|\Omega(-\operatorname{sgn}(\xi_j)e_j)
\]
whenever \(\xi_j\neq0\). This motivates the following choice of probability measures. For each \(\xi\in E\), define
\[
\nu_\xi=\frac1{Z_\xi}
\left(
\delta_\xi+
\sum_{\xi_j\neq0}|\xi_j|
\delta_{-\operatorname{sgn}(\xi_j)e_j}
\right),
\qquad
Z_\xi=1+\sum_{j=1}^d|\xi_j|.
\]
By construction,
\[
Z_\xi\int_{S^{d-1}}\theta\,d\nu_\xi(\theta)
=\xi-\sum_{j=1}^d\xi_je_j=0.
\]
 Moreover,
\[
\begin{aligned}
Z_\xi\int_{S^{d-1}}\Omega\,d\nu_\xi
&=\Omega(\xi)+\sum_{\xi_j\neq0}
|\xi_j|\Omega(-\operatorname{sgn}(\xi_j)e_j)=\Omega(\xi)-\sum_{j=1}^d\xi_j\Omega(e_j).
\end{aligned}
\]
Consequently,
\[
\int_{S^{d-1}}\Omega\,d\nu_\xi=0
\qquad\text{for every }\xi\in E
\]
if and only if (ii) holds.

Applying Lemma \ref{lem:glue} to the countable family \((\nu_\xi)_{\xi\in E}\), we obtain a single pair of nonnegative functions
\[
b,c\in C^\infty(\mathbb R^d)\cap L^2(\mathbb R^d)
\]
with disjoint closed supports, independent of \(\Omega\), such that \(\mathcal C_{b,c}T_\Omega\) is compact on \(L^2(\mathbb R^d)\) if (ii) holds and unbounded otherwise.

In particular, since each coordinate function \(\pi_j\) satisfies (ii), the mixed commutators \(\mathcal C_{b,c}R_j\) are compact on \(L^2(\mathbb R^d)\) for all \(1\leq j\leq d\). Thus, if (i) holds, then \(\mathcal C_{b,c}T_\Omega\) is bounded for this pair of symbols, which forces (ii). This completes the proof.
\end{proof}
\section*{Acknowledgments}

The authors are deeply grateful to their advisor, Professor Kangwei Li,
for inspiring the main question of this paper and for his guidance
and constant encouragement.
\section*{Declaration of AI use}

The authors used ChatGPT to improve the exposition and to assist
in checking mathematical arguments. The authors take full
responsibility for the content of this paper.
\bibliographystyle{amsplain}
\bibliography{kernel-rigidity-refs}
\end{document}